\documentclass[11pt]{amsart}
\usepackage[parfill]{parskip}    

\usepackage[hidelinks]{hyperref}
\usepackage{url}
\usepackage{amsmath}
\usepackage{graphicx}
\usepackage{amssymb}
\usepackage{mathtools}
\usepackage[T1]{fontenc}
\usepackage{tikz}
\usepackage{enumerate}

\newcommand*{\rom}[1]{\expandafter\@slowromancap\romannumeral #1@}
\newcommand{\RNum}[1]{\uppercase\expandafter{\romannumeral #1\relax}}
\newcommand{\Z}{\mathbb{Z}}  
\newcommand{\Q}{\mathbb{Q}}
\newcommand{\acts}{\curvearrowright}

\newcommand\labs[1]{\left\lvert#1\right\rvert} 

\newcommand\lnorm[1]{\left\lVert#1\right\rVert}

\renewcommand{\hat}[1]{\widehat{#1}}

\renewcommand{\leq}{\leqslant}
\renewcommand{\geq}{\geqslant}

\theoremstyle{plain} 
\newtheorem{thm}{Theorem}[section]
\newtheorem{lem}[thm]{Lemma}
\newtheorem{pro}[thm]{Proposition}
\newtheorem{cor}[thm]{Corollary}

\newtheorem{qu}{Question}

\theoremstyle{definition} 

\newtheorem{defn}[thm]{Definition}

\theoremstyle{remark} 
\newtheorem{rema}[thm]{Remark}
\newtheorem*{ack}{Acknowledgements}

\title{On polynomial images of difference sets of large subsets of $\Z^d$}
\author{Sean Skinner}

\address{School of Mathematics and Statistics, University of Sydney, Australia}
\curraddr{}
\email{sean.skinner@sydney.edu.au}
\thanks{}

\date{\today}                                           

\begin{document}

\begin{abstract}
Answering a question of Fish \cite{F}, Goswami and Liu \cite{GL} proved that for every $\delta>0$ there exists a positive integer $k=k(\delta)$ such that
\[
 k\Z\subseteq\{xy:(x,y)\in E-E\}
\]
for every $E\subset \Z^2$ with $d^*(E)\geq \delta$. We give a short, self-contained ergodic proof of this result and extend it to a much larger class of homogeneous polynomials.
The key step is a new transference principle that allows us to deduce recurrence properties of $\Z^d$-actions from recurrence properties of $\Q^d$-actions.
\end{abstract}
\maketitle
\section{Introduction}
We say that a set $E \subseteq \Z^d$ is \textit{large} if it has positive upper Banach density, i.e. if
\[ d^*(E):= \limsup_{N\to \infty} \sup_{t\in \Z^d} \frac{\labs{E \cap (\{1,2,\ldots,N\}^d+t)}}{N^d}>0.\]
Various fascinating results in density Ramsey theory are concerned with studying the structure of the \textit{difference sets} of large subsets of $\Z^d$, where the difference set of a subset $E\subset \Z^d$ is the set
\[ E-E:= \{x-y\, : \, x,y\in E\}.\]

Of particular interest for this article is the following theorem of Fish.
\begin{thm}[Fish {\cite[Corollary~1.1]{F}}]
Let $E\subset \Z^2$ have $d^*(E)>0$ and suppose further that $E$ is a product set, i.e. that $E = E_1 \times E_2$ for some $E_1,E_2 \subset \Z$. Then there exists a positive integer $k=k(d^*(E))$ such that
\[ k \Z \subset \{xy \, : \, (x,y) \in E-E\}.\]
\end{thm}
In Problem 2 of the same paper, Fish asks if one can remove the assumption that $E$ is a product set. An answer in the affirmative was recently given by Goswami and Liu.
\begin{thm}[Goswami--Liu \cite{GL}]\label{Th: GL}
Let $E\subset \Z^2$ have $d^*(E)>0$. Then there exists a positive integer $k=k(d^*(E))$ such that
\[ k \Z \subset \{xy \, : \, (x,y) \in E-E\}.\]
\end{thm}
Goswami and Liu give a Fourier-analytic proof of Theorem~\ref{Th: GL} using a classification of ergodic probability measures on $\hat{\Q}^2$ invariant under the \textit{reciprocal scaling action} of $\Q^\times$. They deduce this classification from a disjointness theorem of Einsiedler and Lindenstrauss for higher-rank actions on tori and solenoids \cite[Corollary~1.4]{EL22}. The same classification is also a special case of a result of Bj\"{o}rklund and Fish \cite[Corollary~1.6]{BF25}.

In this article we present a short, self-contained ergodic proof of Theorem~\ref{Th: GL}. It turns out that the same argument generalises in a very straightforward way to establish the analogous conclusion for a much wider class of polynomials than just the monomial $xy$.

To state our main theorem, we recall a definition of Bulinski and Fish \cite{BF24} which captures the uniform version of the same phenomenon which was first studied by Bj\"{o}rklund and Fish \cite{BF16}.

\begin{defn}
We say that a polynomial $P\in \Z[x_1,\ldots,x_d]$ is \textit{uniformly virtually recurrent} if for every $\delta>0$ there exists a positive integer $k=k(\delta)$ such that
\[P(k\Z^d)\subset P(E-E)\quad \text{ for every } E\subset \Z^d \text{ with }d^*(E)\geq \delta.\]
\end{defn}
\begin{rema}
The term \textit{uniformly} refers to the fact that the same $k$ works for all sets with upper Banach density at least $\delta$. The term \textit{virtually} comes from geometric group theory where it is understood to mean \textit{up to a finite index subgroup}. See \cite[Definition 1.5]{BF24} for further remarks on the definition.
\end{rema}
\begin{thm}[Main theorem]\label{Th: Main Thm}
Let $P\in \Z[x_1,\ldots,x_d]$ be an integer form\footnote{By a \textit{form} we mean a homogeneous polynomial, i.e. a polynomial such that all of its terms are of a fixed common degree.} in $d\geq 2$ variables. Assume further that there exist linearly independent vectors $u,v\in \Z^d$ with the following properties.
\begin{enumerate}[(i)]
\item The restriction of $P$ to the plane spanned by $u$ and $v$ is a non-trivial mixed monomial, i.e. there exist integers $l,m\geq 1$ and $c\neq 0$ such that
\[ P(xu+yv) = c x^ly^m \qquad \text{for every }x,y\in \Z.\]
\item Some integer $h\geq 1$ has that
\[ P(h\Z^d) \subset P(\Z u+\Z v).\]
\end{enumerate}
Then $P$ is uniformly virtually recurrent.
\end{thm}
\begin{cor}\label{Cor: The actual forms}
The following integer forms are uniformly virtually recurrent.
\begin{enumerate}[(i)]
\item Every quadratic form rationally equivalent\footnote{Two forms $P,Q \in \Q [x_1,\ldots,x_d]$ are rationally equivalent if there exists some invertible rational change of coordinates $g\in \mathrm{GL}_{d}(\Q)$ for which $P=Q\circ g$.} to
\[
 x_1x_2+Q(x_3,\ldots,x_d),
\]
where $Q$ is a possibly zero rational quadratic form.

\item Every binary form rationally equivalent to $cx^l y^m$,
where $c\in\Q^\times$ and $l,m\geq1$.
\item Every form of degree at least two which has degree one
in some variable.

\end{enumerate}
\end{cor}
Theorem~\ref{Th: Main Thm} not only provides a very large class of new examples of uniformly virtually recurrent forms, but to the best of our knowledge, it also recovers all previously known examples of uniformly virtually recurrent forms in the literature. For instance, part~(i) of Corollary~\ref{Cor: The actual forms} recovers the results of Goswami and Liu
\cite{GL} for $xy$ and $x^2-y^2$, as well as both cases of
Bulinski and Fish \cite[Theorem~1.3]{BF24} for $xy-z^2$
and $x^2-y^2-z^2$. Part (iii) also recovers a number
of more exotic examples such as those obtained as consequences of \cite[Theorem~A]{BF24}.

Perhaps more surprisingly, Theorem~\ref{Th: Main Thm} also applies to the sum of four cubes as a result of the identity
\[ (a+b)^3+(a-b)^3+(-a)^3+(-a)^3=6ab^2.\]
In contrast, it is not known whether $x^3+y^3+z^3$ is uniformly virtually recurrent.

We prove Theorem~\ref{Th: Main Thm} using ergodic theory. The main new insight allowing us to give such a short proof of Theorem~\ref{Th: GL} is a \textit{transference of recurrence} statement, proved in Section \ref{Sec: Transference of recurrence}, which allows us to deduce recurrence properties for $\Z^d$-actions from recurrence properties of $\Q^d$-actions. With this statement in hand, Theorem~\ref{Th: GL} and Theorem~\ref{Th: Main Thm} can then be easily deduced from the following special case of a result of Bj\"{o}rklund and Fish.

\begin{thm}[Bj\"{o}rklund--Fish {\cite[Lemma~8.8]{BF25}}]\label{Th: Recurrence}
For all integers $l,m\geq 1$, the set
\[ H_{l,m}:= \{(s^m,s^{-l}) \, : \, s\in \Q^\times\}\subset \Q^2\]
is a set of recurrence for probability-preserving $\Q^2$-actions.
\end{thm}
\begin{rema}
The original result of Bj\"{o}rklund and Fish is far more general. They show that for every countably infinite field $\mathbb{K}$ and all nonzero
integers $k_1,\ldots,k_d$, the set
\[
   \{(s^{k_1},\ldots,s^{k_d}):s\in \mathbb{K}^\times\} \subset \mathbb{K}^d
\]
is a set of recurrence for the additive group $(\mathbb{K}^d,+)$.
\end{rema}
We prove Theorem~\ref{Th: Main Thm} and Corollary~\ref{Cor: The actual forms} in Section~\ref{Section: Proof of main thm} and pose some further questions in Section~\ref{Sec: Questions}.

In Appendix~\ref{App: Proof of recurrence} we give a short alternative proof of Theorem~\ref{Th: Recurrence}. Our argument follows the general strategy of Björklund and Fish, but in this special case a direct application of the van der Corput inequality allows us to avoid their general measure classification results.

\begin{ack}
The author acknowledges substantial use of ChatGPT (OpenAI) in the development of this work. The majority of the mathematical arguments were found by the AI, although all of them underwent a further process of refinement and development via extended mathematical exchanges between the author and the AI. The author has verified all of the proofs and takes responsibility for the final text. In particular, the manuscript itself was entirely written by the author. 
The author thanks OpenAI for access through its ChatGPT for Academic Researchers program and acknowledges support from the Australian Research Council through grant DP240100472.
\end{ack}

\section{Transference of Recurrence} \label{Sec: Transference of recurrence}
Recall that a F{\o}lner sequence in a countable abelian group $G$ is a sequence $(F_N)$ of finite nonempty subsets of $G$ such that, for every $g \in G$,
\[ \frac{\labs{F_N \triangle (F_N+g)}}{\labs{F_N}}\to 0\]
where $\triangle$ is symmetric set difference. The group $G$ is amenable if it admits a F{\o}lner sequence. For instance, the sets
\[ F_N = \left( [-N,N]\cap \frac{1}{N!}\Z\right)^d \subset \Q^d\]
form a F{\o}lner sequence for the additive group $\Q^d$ and, if $p_i$ denotes the $i\text{th}$ prime, the sets
\[ \Phi_N = \left\{ \pm p_1^{e_1}\ldots p_N^{e_N} \, : \, e_1,\ldots,e_N \in [-N,N]\cap \Z\right\}\subset \Q^\times\]
form a F{\o}lner sequence for the multiplicative group $\Q^\times$, so in particular $\Q^d$ and $\Q^\times$ are both amenable.
\begin{defn}\label{Def: recurrence}
Let $G$ be a group with identity $e$. For $\delta>0$, a set $R\subset G\setminus\{e\}$ is called a \textit{set of $\delta$-recurrence} if, for every probability-preserving action $T:G\acts (X,\mu)$ and every\footnote{We choose not to include the underlying $\sigma$-algebra in our notation and moving forward all subsets of a measurable space that we consider will be assumed to be measurable.} $A\subset X$ with $\mu(A)\geq\delta$ there exists some $r \in R$ such that
\[ \mu(A\cap T_r A)>0.\]
If the same conclusion holds for all sets $A$ of positive measure then $R$ is called a \textit{set of recurrence}.
\end{defn}
We will make use of the following finitistic consequence of a set being a set of recurrence. 
\begin{lem}[{\cite[Claim~5.19]{Ack22}}]\label{Lem: Finitistic}
Let $R\subset \Q^d$ be a set of recurrence. Then for every $\delta>0$ there is a finite nonempty set $F=F(\delta)\subset \Q^d$ such that every $B \subset F$ with $\labs{B}\geq \delta \labs{F}$ satisfies $(B-B)\cap R \neq \emptyset$.
\end{lem}
\begin{proof}
Let $(F_N)$ be a F{\o}lner sequence in $\Q^d$. If the result fails, then there is some $0<\delta\leq 1$ and a sequence of sets $B_N \subset F_N$ with $\labs{B_N}\geq \delta \labs{F_N}$ such that $(B_N - B_N)\cap R = \emptyset$. Write $\Omega =\{0,1\}^{\Q^d}$ and for each $t\in \Q^d$ let $S_t: \Omega \to \Omega$ be the shift map defined by
\[ (S_t \omega)(q) = \omega(q+t) \qquad \text{for any }\omega \in \Omega\text{ and any }q\in \Q^d.\]
Each $\mathbf{1}_{B_N}$ is a point in $\Omega$ and so
\[ \nu_N:= \frac{1}{\labs{F_N}}\sum_{t\in F_N} \delta_{S_t \mathbf{1}_{B_N} }\]
defines a sequence of probability measures on $\Omega$. Since $\Omega$ is compact and metrizable, $(\nu_N)$ has a weak-* subsequential limit $\nu$. The F{\o}lner property of $(F_N)$ makes $S: \Q^d \acts (\Omega,\nu)$ a probability-preserving action.

Let $C=\{\omega\in\Omega:\omega(0)=1\}$. By construction,
$\nu_N(C)=\labs{B_N}/\labs{F_N}\geq\delta$. For $v\in R$, we have $S_v C=\{\omega\in\Omega:\omega(-v)=1\}$.
Thus $S_t\mathbf{1}_{B_N}$ belongs to $C\cap S_v C$ precisely when
$t$ and $t-v$ both belong to $B_N$. This would give $v=t-(t-v)\in B_N-B_N$,
contrary to $(B_N-B_N)\cap R=\emptyset$.
As $C$ and $C\cap S_v C$ are clopen, their measures pass to the weak-* limit, giving
\[
   \nu(C)\geq\delta
   \qquad\text{and}\qquad
   \nu(C\cap S_v C)=0 \quad\text{for every } v\in R,
\]
but this contradicts that $R$ is a set of recurrence.
\end{proof}
\begin{rema}
The same proof works for any countable amenable group $G$, and the converse also holds in this generality. For a proof of the converse in the abelian case, see
Ackelsberg \cite[\S5.4]{Ack22}.
\end{rema}
\begin{pro}[Transference of recurrence]\label{Prop: Transference of recurrence}
For a set $R\subset \Q^d\setminus\{0\}$, the following are equivalent.
\begin{enumerate}[(i)]
\item $R$ is a set of recurrence for $\Q^d$-systems.
\item For every $\delta>0$ there is a positive integer $D=D(\delta,R)$ such that $DR\cap \Z^d$ is a set of $\delta$-recurrence for $\Z^d$-systems.
\end{enumerate}
\end{pro}
\begin{proof}
We first show that $(i)\implies (ii)$. Let $R\subset \Q^d$ be a set of recurrence and fix $\delta>0$. Let $F=F(\delta/2)\subset \Q^d$ be as in the conclusion of Lemma \ref{Lem: Finitistic} and choose an integer $D\geq 1$ such that $DF\subset \Z^d$. Let $T:\Z^d\acts (X,\mu)$ be probability-preserving and let $A\subset X$ have $\mu(A)\geq \delta$. Consider the set $B_x = \{q\in F\, : \, T_{Dq}x \in A\}$.
Since
\[ \int_X \labs{B_x}\, d\mu = \int_X \sum_{q\in F} \mathbf{1}_{A}(T_{Dq}(x))d\mu = \labs{F}\mu(A)\geq \delta \labs{F}\]
the set $\{x \in X \, : \,\labs{B_x}\geq (\delta/2)\labs{F}\}$ must have positive measure. For any $x$ in this set, our choice of $F$ guarantees that there exist $q,q'\in B_x$ with $q-q'\in R$. Since $B_x \subset F$ and $F$ is finite, there are only finitely many possible pairs, so one fixed pair must work for a positive measure set of $x$'s. Let $q,q'$ be this pair for which $q,q'\in B_x$ for all $x$ in a set of positive measure. Unpacking the definition of $B_x$ then gives that
\[ \mu(T_{-Dq}A\cap T_{-Dq'}A) = \mu(A\cap T_{D(q-q')}A)>0\]
as required.

For $(ii)\implies (i)$, let $R\subset \Q^d$ satisfy (ii) and suppose that $T:\Q^d \acts (X,\mu)$ is probability-preserving with a positive measure set $A$. Put $\delta = \mu(A)>0$ and pick $D=D(\delta,R)$ as in (ii). Then $DR\cap \Z^d$ is a set of $\delta$-recurrence for $\Z^d$-systems, and applying this observation to the $\Z^d$-action $S_v = T_{v/D}$ gives that $\mu(A\cap S_v A) = \mu(A\cap T_{v/D}A)>0$ for some non-zero $v \in DR\cap \Z^d$, so $v/D\in R$ is as required.
\end{proof}

\section{Proof of Theorem~\ref{Th: Main Thm} and Corollary~\ref{Cor: The actual forms}}\label{Section: Proof of main thm}
Before proving Theorem~\ref{Th: Main Thm}, let us first give a direct proof of the fact that $xy$ is uniformly virtually recurrent using Theorem~\ref{Th: Recurrence} and our transference of recurrence.
\begin{proof}[Proof of Theorem~\ref{Th: GL}]
Let $P(x,y)=xy$ and fix some $\delta>0$. By Theorem~\ref{Th: Recurrence}, the set $H_{1,1}=\{(s,s^{-1}) \, : \, s \in \Q^\times\}$ is a set of recurrence for $\Q^2$, and so Proposition \ref{Prop: Transference of recurrence} ensures that there exists an integer $D=D(\delta)\geq 1$ for which
\begin{equation}\label{eq: delta recurrence set}
DH_{1,1}\cap \Z^2 = \{(x,y)\in \Z^2 \, : \, xy=D^2\}
\end{equation}
is a set of $\delta$-recurrence for $\Z^2$. Let $E\subset \Z^2$ have $d^*(E)\geq \delta$. By Furstenberg's correspondence principle \cite[Theorem~2.8]{BFM21} there exists a probability-preserving action $T:\Z^2 \acts (X,\mu)$ and a set $A\subset X$ with $\mu(A)= d^*(E) \geq \delta$ for which
\begin{equation}\label{eq: FCP in xy proof}
\mu(A\cap T_v A)>0 \implies v\in E-E.
\end{equation}
For any $n\in \Z$ we can apply the $\delta$-recurrence of the set in equation \eqref{eq: delta recurrence set} to the action $S_{(x,y)}:=T_{(x,ny)}$ on $(X,\mu)$ to find $(x,y) \in \Z^2$ with $xy=D^2$ satisfying that $\mu(A\cap T_{(x,ny)}A)>0$, and so equation \eqref{eq: FCP in xy proof} gives that $(x,ny)\in E-E$. Hence $D^2n \in P(E-E)$. Since $n\in \Z$ was arbitrary, $k=D^2$ is as required.
\end{proof}
A slight modification of the same proof gives the following lemma that we will use to prove Theorem~\ref{Th: Main Thm}.
\begin{lem}\label{Lemma: Lemma that makes hyperbola in level set argument work}
For any integers $l,m\geq 1$ and any $\delta>0$, there exists a positive integer $D=D(l,m,\delta)$ such that, for every $d\geq 1$, every $E\subset \Z^d$ with $d^*(E)\geq \delta$ and every $u,v\in \Z^d$, there exists some $s\in \Q^\times$ with
\[ D(s^mu+s^{-l}v) \in E-E.\]
\end{lem}

\begin{proof}
Repeat the proof of Theorem~\ref{Th: GL} given above with two minor modifications. Replace $H_{1,1}$ with $H_{l,m}$, which is a set of recurrence by Theorem~\ref{Th: Recurrence}, and replace the action $S_{(x,y)} = T_{(x,ny)}$ with the action $S_{(x,y)} = T_{xu+yv}$.
\end{proof}
The key point of Lemma \ref{Lemma: Lemma that makes hyperbola in level set argument work} is that $D$ is independent of $d,u$, and $v$.

\begin{proof}[Proof of Theorem~\ref{Th: Main Thm}]
Let $P$ be as in the statement of Theorem~\ref{Th: Main Thm}. By assumption (i) there exist integers $l,m\geq 1, c\neq 0$, and linearly independent vectors $u,v \in \Z^d$ such that 
\begin{equation}\label{eq: P is monomial on plane}
 P(xu+yv) = cx^l y^m \qquad \text{for all }x,y\in \Z.
\end{equation}
Fix $\delta>0$ and let $D=D(l,m,\delta)$ be as in Lemma \ref{Lemma: Lemma that makes hyperbola in level set argument work}. Fix some $E\subset \Z^d$ with $d^*(E)\geq \delta$. By our choice of $D$, for every $a,b\in \Z$ there exists $s\in \Q^\times$ such that
\[ D(s^m (au)+s^{-l}(bv)) \in E-E.\]
By equation \eqref{eq: P is monomial on plane} it follows that
\[ P(D(s^m (au)+s^{-l}(bv))) = c (Das^m)^l(Dbs^{-l})^m = D^{l+m}c a^lb^m \in P(E-E)\]
for every $a,b\in \Z$, but equation \eqref{eq: P is monomial on plane} also gives that
\[D^{l+m}c a^l b^m = D^{l+m} P(au+bv) \qquad \text{for all }a,b\in \Z,\]
so we have shown that
\[D^{l+m}P(\Z u + \Z v) \subset P(E-E).\]
Finally, since $P$ is a form of degree $l+m$, then our second assumption that $P(h\Z^d)\subset P(\Z u+\Z v)$ for some integer $h\geq 1$ gives that
\[ P(Dh \Z^d) = D^{l+m}P(h\Z^d) \subset D^{l+m}P(\Z u + \Z v) \subset P(E-E),\]
and so $P$ is uniformly virtually recurrent.
\end{proof}
\begin{proof}[Proof of Corollary~\ref{Cor: The actual forms}]
Let $P\in \Z[x_1,\ldots,x_d]$ be an integer form. We first claim that both assumptions of Theorem~\ref{Th: Main Thm} will be satisfied if we can find $u,v\in \Q^d$ linearly independent such that
\[ P(xu+yv) = c x^l y^m \quad \text{for all } x,y\in \Z\]
for some $c\in \Q^\times$ and integers $l,m\geq 1$, provided we also have that
\[d=2 \qquad\text{ or }\qquad  \min\{l,m\}=1.\]
Indeed, by homogeneity we can clear denominators and assume that $u,v\in \Z^d$ and $c \in \Z \setminus \{0\}$, which then gives the first assumption of Theorem~\ref{Th: Main Thm}. The second assumption follows when $d=2$ since then $\Z u+\Z v$ has finite index in $\Z^2$ and so must contain $h\Z^2$ for some integer $h\geq 1$. It also follows if $\min\{l,m\}=1$ since then
\[ P(\labs{c}\Z^d)\subset c \Z  = P(\Z u + \Z v).\]

Parts (i) and (ii) of the corollary then follow from Theorem~\ref{Th: Main Thm} and the claim by taking $u$ and $v$ to be the first two columns of the corresponding rational change of coordinates.

For part (iii), assume $\deg P = r\geq 2$ and, by relabelling variables if needed, write
\[ P(x,z) = x A(z) + B(z) \quad \text{ for }x \in \Z\text{ and }z \in \Z^{d-1}\]
where $A$ is a non-zero form of degree $r-1$ and $B$ is a possibly zero form of degree $r$. Choose $w\in \Z^{d-1}$ with $A(w)\neq 0$ and pick
\[ u=(1,0,\ldots,0) \quad \text{and} \quad v = \left(-\frac{B(w)}{A(w)},w \right).\]
Then $u$ and $v$ are linearly independent and homogeneity gives that
\[ P(xu+yv) = \left(x-\frac{B(w)}{A(w)} y\right) y^{r-1}A(w) + y^r B(w) = A(w)xy^{r-1}\]
for any $x,y\in \Z$. By the claim and Theorem~\ref{Th: Main Thm} we then have that $P$ is uniformly virtually recurrent.
\end{proof}

\section{Further questions}\label{Sec: Questions}
Naturally, we would like to classify all uniformly virtually recurrent integer polynomials, yet even for the class of integer forms this currently appears to be a very difficult task. With progress towards this more ambitious goal in mind, we pose four concrete questions.
\begin{qu}
Is every uniformly virtually recurrent quadratic integer form rationally equivalent to $x_1x_2 + Q(x_3,\ldots,x_d)$ for some possibly zero rational quadratic form $Q$?
\end{qu}
\begin{qu}
Is every uniformly virtually recurrent binary integer form rationally equivalent to $cx^l y^m$ for some $c\in \Q^\times$ and integers $l,m\geq 1$?
\end{qu}
\begin{qu}
Is the form $x^3+y^3+z^3$ uniformly virtually recurrent?
\end{qu}
Our final question concerns the dependence of $k$ on $E$.
Following the terminology of Bulinski and Fish \cite[Definition~1.5]{BF24}, we call a polynomial $P\in \Z[x_1,\ldots,x_d]$ \textit{virtually recurrent} if for every $E\subset \Z^d$ with $d^*(E)>0$ there exists a positive integer $k=k(E)$ with
\[P(k\Z^d)\subset P(E-E).\]
In particular, Bj\"{o}rklund and Bulinski \cite[Theorem~1.3]{BB17} showed that every nondegenerate indefinite quadratic form in at least three variables is virtually recurrent. An earlier result of Magyar \cite{Mag08} implies that $x_1^2+\ldots+x_d^2$ is virtually recurrent for $d\geq 5$.
\begin{qu}
Is every virtually recurrent polynomial also uniformly virtually recurrent?
\end{qu}

\appendix
\section{An alternative proof of Theorem~\ref{Th: Recurrence}}\label{App: Proof of recurrence}
We give $\Q$ the discrete topology and denote by $\Lambda = \hat{\Q}$ the dual of $\Q$ consisting of all continuous homomorphisms $\chi: \Q \to S^1$. We note that $\Lambda$ is a compact metrizable group with the topology of pointwise convergence. We define an action of $\Q^\times$ on $\Lambda$ by setting
\[(s\chi)(x)= \chi(sx) \quad\text{ for every }s\in \Q^\times, \chi \in \Lambda,\text{ and }x \in \Q.\]

We identify the dual $\hat{\Q^2}$ with $\Lambda^2$ so that any element of $\hat{\Q^2}$ can be written as a map $(x,y) \mapsto \chi(x)\phi(y)$ for some $(\chi,\phi) \in \Lambda^2$.
We will make repeated use of the fact that the characters $e_x(\chi) = \chi(x)$ for $x\in \Q$ are orthogonal in $L^2(\Lambda,h_\Lambda)$, where $h_\Lambda$ denotes the Haar probability measure on $\Lambda$. For finite measures $\rho$ on $\Lambda$ and $\sigma$ on $\Lambda^2$, we define their Fourier transforms by
\begin{align*}
\hat{\rho}(x) &= \int_{\Lambda} \chi(x)\,d\rho(\chi)
    && \text{for every } x\in\Q, \text{ and }\\
\hat{\sigma}(x,y) &= \int_{\Lambda^2} \chi(x)\phi(y)\,d\sigma(\chi,\phi)
    && \text{for every } (x,y)\in\Q^2.
\end{align*}
Fourier uniqueness says that a measure is completely determined by its Fourier transform.
For a probability-preserving action $T:\Q^2 \acts (X,\mu)$ and a function $f\in L^2(\mu)$, we write $T_v f=f\circ T_{-v}$. With the inner product $\langle f,g\rangle_{L^2(\mu)}=\int_X f\,\overline{g}\,d\mu$, Bochner's spectral theorem gives, for each $f\in L^2(\mu)$, a finite positive measure $\sigma_f$ on $\Lambda^2$ satisfying that
\[ \hat{\sigma_f}(v) = \langle T_v f,f\rangle_{L^2(\mu)} \quad \text{for every }v\in \Q^2.\]

For the remainder of this appendix, fix integers $l,m\geq 1$ and write
\[v_s = (s^m,s^{-l})\qquad \text{so that} \qquad H_{l,m}=\{v_s \, : \, s\in \Q^\times\}.\]
Theorem~\ref{Th: Recurrence} is an immediate consequence of the following Khintchine-type theorem.
\begin{thm}\label{Thm: Khintchin type}
Let $T:\Q^2 \acts (X,\mu)$ be a probability-preserving action and let $A\subset X$ have $\mu(A)>0$. For any multiplicative F{\o}lner sequence $(\Phi_N)$ in $\Q^\times$ we have that
\[ \liminf_{N\to \infty} \frac{1}{\labs{\Phi_N}} \sum_{s \in \Phi_N} \mu\left( A\cap T_{v_s}A \right) \geq \mu(A)^2.\]
\end{thm}
The hard part of the proof of Theorem~\ref{Thm: Khintchin type} is the following property of finite measures on $\Lambda^2$ which are invariant under the reciprocal scaling action of $\Q^\times$ on $\Lambda^2$ defined by
\[D_s(\chi,\phi)=(s^m \chi, s^{-l}\phi) \quad \text{for }s \in \Q^\times.\]

\begin{pro}\label{Prop: Pos fourier coef}
Write $\mathbf{1}\in\Lambda$ for the trivial character. Let $\sigma$ be a finite measure on $\Lambda^2$ which is invariant under every $D_s$. Then $\hat{\sigma}(1,1)$ is real and satisfies $\hat{\sigma}(1,1)= \sigma(\{(\mathbf{1},\mathbf{1})\})$.
\end{pro}
\begin{proof}[Proof of Theorem~\ref{Thm: Khintchin type} using Proposition \ref{Prop: Pos fourier coef}]
Fix a set $A\subset X$ of positive measure and a probability-preserving action $T:\Q^2 \acts (X,\mu)$. Let $\nu$ be the spectral measure of the function $\mathbf{1}_A - \mu(A)$ so that
\[ \mu(A\cap T_v A) = \langle T_v\mathbf{1}_A,\mathbf{1}_A\rangle = \mu(A)^2+\hat{\nu}(v) \quad \text{for every }v\in \Q^2.\]
Let $(\Phi_N)$ be a multiplicative F{\o}lner sequence in $\Q^\times$ and define measures
\[ \nu_N := \frac{1}{\labs{\Phi_N}}\sum_{s\in \Phi_N} (D_s)_* \nu\]
where $(D_s)_* \nu$ is the pushforward of $\nu$ under $D_s$. By the definition of $D_s$, $\hat{(D_s)_*\nu}(x,y)=\hat{\nu}(s^m x,s^{-l}y)$. Evaluating at $(1,1)$ and averaging gives
\begin{equation}\label{eq: finite average}
\frac{1}{\labs{\Phi_N}}\sum_{s\in \Phi_N} \mu(A\cap T_{v_s}A) = \mu(A)^2 + \hat{\nu_N}(1,1).
\end{equation}
Now pass to a subsequence along which the limit inferior is realised. Since $\Lambda^2$ is compact and metrizable and the $\nu_N$ have the same total mass, we can pass to a further subsequence $(N_j)$ along which the measures $\nu_{N_j}$ converge to a measure $\sigma$ in the weak-* topology. That $(\Phi_N)$ is a multiplicative F{\o}lner sequence ensures that $\sigma$ is invariant under every $D_s$. 
Since the evaluation function $(\chi,\phi)\mapsto \chi(1)\phi(1)$ is continuous, weak-* convergence gives that
\[ \hat{\nu_{N_j}}(1,1) = \int_{\Lambda^2} \chi(1)\phi(1) \, d\nu_{N_j} \to \int_{\Lambda^2} \chi(1)\phi(1) \, d\sigma = \hat{\sigma}(1,1).\]
Taking the limit of equation \eqref{eq: finite average} along our subsequence $N_j$ then shows that
\begin{align*}
\liminf_{N\to \infty}\frac{1}{\labs{\Phi_N}}\sum_{s\in \Phi_N} \mu(A\cap T_{v_s}A) &= \lim_{j\to \infty} \left(\mu(A)^2+\hat{\nu_{N_j}}(1,1)\right) \\
&= \mu(A)^2 + \hat{\sigma}(1,1)\geq \mu(A)^2
\end{align*}
where the final inequality follows since Proposition \ref{Prop: Pos fourier coef} implies that $\hat{\sigma}(1,1)= \sigma(\{(\mathbf{1},\mathbf{1})\})\geq 0$.
\end{proof}
The following two lemmata will help us prove Proposition \ref{Prop: Pos fourier coef}.
\begin{lem}\label{Lemma: For scaling invariant measure}
Let $k$ be a positive integer and let $\rho$ be a probability measure on $\Lambda$ which is invariant under $\chi \mapsto s^k \chi$ for every $s\in \Q^\times$. Put $p =\rho(\{\mathbf{1}\})$. Then we have that
\begin{equation} \rho = p\delta_{\mathbf{1}} + (1-p)h_\Lambda. \label{eq: the 2 measures}
\end{equation}
\end{lem}
\begin{proof}
By Fourier uniqueness it suffices to show that the two measures on either side of equation \eqref{eq: the 2 measures} have the same Fourier coefficients. Clearly their Fourier coefficients at $x=0$ coincide since they are both probability measures.
So fix some non-zero $x\in \Q$, and let $(F_N)$ be an additive F{\o}lner sequence in $\Q$. We can assume that each $F_N$ does not contain $0$ since if $(F_N)$ is F{\o}lner then so is $(F_N\setminus \{0\})$. The assumed invariance of $\rho$ gives that
\[ \hat{\rho}(x) = \int_{\Lambda} \frac{1}{\labs{F_N}} \sum_{s\in F_N}\chi(s^k x) \, d\rho(\chi).\]
The inner average equals $1$ for $\chi = \mathbf{1}$ and goes to $0$ for every other $\chi$ by polynomial Weyl equidistribution\footnote{See \cite[Theorem~4.1]{BFM22}.}. Dominated convergence then gives that $\hat{\rho}(x)=p$ for every $x\neq 0$. By direct computation using orthogonality of characters on $L^2(h_{\Lambda})$, these are exactly the non-zero frequency coefficients of $p\delta_{\mathbf{1}}+(1-p)h_\Lambda$.
\end{proof}
\begin{lem}\label{Lemma: second marginal is haar case}
Let $\sigma$ be a probability measure on $\Lambda^2$ whose second marginal is $h_\Lambda$. Let $P\in \Q[t]$ and let $R=A/B$ where $A,B\in \Q[t]$ are non-zero, $\deg A < \deg B$, and $B(n)\neq 0$ for every $n\geq 1$. Then
\[  \lim_{N\to \infty}\lnorm{\frac{1}{N} \sum_{n=1}^N \chi\left(P(n)\right)\phi\left(R(n)\right)}_{L^2(\sigma)}=0.\] 
\end{lem}
\begin{proof}
We induct on the degree of $P$, starting with the case when $P=c$ for some constant $c\in \Q$. By expanding the square and using that the second marginal of $\sigma$ is Haar we have that
\begin{align}
\lnorm{\frac{1}{N} \sum_{n=1}^N \chi\left(P(n)\right)\phi\left(R(n)\right)}_{L^2(\sigma)}^2  &= \frac{1}{N^2} \sum_{1\leq n,j\leq N} \int_{\Lambda} \phi(R(n)-R(j)) \, d h_{\Lambda}(\phi) \nonumber \\
&=\frac{\labs{\{(n,j)\in \{1,\ldots,N\}^2 \, : \, R(n) = R(j)\}}}{N^2}, \label{eq: Counting solutions}
\end{align} 
where the second equality uses orthogonality of characters in $L^2(h_\Lambda)$. The right-hand side of equation \eqref{eq: Counting solutions} is at most $(\deg B )/ N$ since for any $q\in \Q$, every solution to $R(j)=q$ must be a root of the non-zero polynomial $A-qB$ whose degree is at most $\deg B$, so the result follows for this case.

Now suppose that $P$ is non-constant and write $u_n = \chi(P(n))\phi(R(n))$. By the Hilbert space van der Corput inequality\footnote{For a bounded sequence $(u_n)$ in a Hilbert space,
$\frac1N\sum_{n=1}^N u_n\to0$ in norm if
$\frac1N\sum_{n=1}^N\langle u_{n+h},u_n\rangle\to0$
for every $h\ge1$ \cite[Theorem~1.4]{Berg87}.} it suffices to show that
\[ \frac{1}{N} \sum_{n=1}^N u_{n+h}\overline{u_n} \to 0 \quad \text{in }L^2(\sigma)\]
for every integer $h\geq 1$. We calculate
\[ u_{n+h}\overline{u_n} = \chi\left(\Delta_h P(n)\right)\phi\left(\Delta_h R(n)\right)\]
where $\Delta_h$ is the discrete difference operator.\footnote{For positive integers $n,h$, write $\Delta_h f(n)=f(n+h)-f(n)$.} But $\Delta_h P$ has degree strictly smaller than $\deg P$ and one can easily verify that $\Delta_h R$ satisfies the same hypotheses as $R$ does, so the result follows from the induction hypothesis.
\end{proof}
\begin{proof}[Proof of Proposition \ref{Prop: Pos fourier coef}]
Let $\sigma$ be a finite measure on $\Lambda^2$ invariant under $D_s$ for every $s\in \Q^\times$. We will split $\sigma$ into two parts according to the $D_s$-invariant set
\[ I:= \{(\chi,\phi)\in \Lambda^2 \, : \, \phi = \mathbf{1}\}.\]
Assume for now that $\sigma$ gives positive mass to both $I$ and $I^c$ (it will be clear that the argument also handles the remaining two edge cases when $I$ or $I^c$ is $\sigma$-null) and write
\[ \sigma_1\coloneqq \frac{\sigma|_{I}}{\sigma(I)} \quad \text{and} \quad \sigma_2\coloneqq \frac{\sigma|_{I^c}}{\sigma(I^c)}.\]
Each normalised restriction is $D_s$-invariant because $I$ is $D_s$-invariant. We also have that
\begin{equation}\label{eq: splitting the mass}
\hat{\sigma}(1,1) = \sigma(I) \hat{\sigma_1}(1,1) + \sigma(I^c) \hat{\sigma_2}(1,1).
\end{equation}

Let $\rho_1$ be the first marginal of $\sigma_1$. Since $\sigma_1$ is supported on $I$, $\hat{\sigma_1}(1,1) = \hat{\rho_1}(1)$. Since $\sigma_1$ is $D_s$-invariant for every $s\in \Q^\times$, $\rho_1$ is invariant under $\chi \mapsto s^m \chi$. Lemma \ref{Lemma: For scaling invariant measure} then gives that
\[ \rho_1 = \rho_1(\{\mathbf{1}\}) \delta_{\mathbf{1}} + \Big(1-\rho_1(\{\mathbf{1}\})\Big) h_{\Lambda}\]
so $\hat{\rho_1}(1) = \rho_1(\{\mathbf{1}\})$, since Haar measure contributes $0$ by orthogonality. By the definition of $\sigma_1$ we have that $\rho_1(\{\mathbf{1}\}) = \sigma_1(\{(\mathbf{1},\mathbf{1})\})$, so we have shown that $\hat{\sigma_1}(1,1) = \sigma_1(\{(\mathbf{1},\mathbf{1})\})$.

We now turn to the contribution from $\sigma_2$. Let $\rho_2$ be the second marginal of $\sigma_2$. Again, $\rho_2$ is invariant under $\phi \mapsto s^{-l}\phi$ for every $s\in \Q^\times$, hence also under $\phi \mapsto s^{l}\phi$ for every $s\in \Q^\times$. On the other hand, $\rho_2$ gives zero mass to $\{\mathbf{1}\}$ by construction, so Lemma \ref{Lemma: For scaling invariant measure} gives that $\rho_2 = h_{\Lambda}$.
By $D_s$-invariance we calculate
\[ \hat{\sigma_2}(1,1) = \int_{\Lambda^2} \frac{1}{N}\sum_{n=1}^{N}\chi(n^m)\phi(n^{-l}) \, d\sigma_2(\chi,\phi),\]
but since $\rho_2 =h_{\Lambda}$ the integrand goes to $0$ in $L^2(\sigma_2)$ by Lemma \ref{Lemma: second marginal is haar case}, so we have that $\hat{\sigma_2}(1,1)=0$.

Combining our observations through equation \eqref{eq: splitting the mass} shows that
\[\hat{\sigma}(1,1) = \sigma(I) \sigma_1(\{(\mathbf{1},\mathbf{1})\}) = \sigma(\{(\mathbf{1},\mathbf{1})\})\]
and so we are done.
\end{proof}

\end{document}